\documentclass[letterpaper,10pt,conference]{ieeeconf}
\IEEEoverridecommandlockouts
\usepackage{ifpdf}
\usepackage{cite}
\usepackage{color}
\usepackage{amsmath,amssymb,amsfonts,mathrsfs}
\usepackage{algorithmic}
\ifpdf
\usepackage{graphicx}
\else
\usepackage[dvipdfm]{graphicx}
\fi
\usepackage{textcomp}
\usepackage{mathtools}
\usepackage{bm}
\usepackage{tikz}
\usetikzlibrary{calc,arrows.meta}
   
    \newtheorem{prop}{Proposition}
     
    \newtheorem{thm}{Theorem}
    \newtheorem{cor}{Corollary}
    \newtheorem{rem}{Remark}

    \allowdisplaybreaks

\begin{document}
\title{Transfer-Error Analysis of Two-Sided Oja-Flow Model Reduction}
\author{Kentaro Ohki
\thanks{This work was supported by JSPS KAKENHI Grant Number JP26K07550. }
\thanks{K. Ohki is with Department of Applied Computer Engineering, Tokai University, Kitakaname 4-1-1, Hiratsuka, Kanagawa 259-1292, Japan (e-mail: ohki@tokai.ac.jp). }
}

\maketitle

\begin{abstract}
Model order reduction approximates the input--output behavior of a high-dimensional linear system with fewer states.
Approximation accuracy is often assessed by the error transfer function on the imaginary axis, but a small frequency-response error there does not guarantee the error system's stability. We analyze two-sided Oja-flow reduction using left and right subspaces computed at finite times. Relative to exact modal truncation, we separate the additional transfer error into contributions from projector mismatch and the trial subspace's invariance defect. Near the modal limit, the reduced state-matrix perturbation is second order in the subspace deviations, whereas residue errors can be first order. On a fixed contour centered at a semisimple retained eigenvalue and enclosing no other full-order eigenvalue, the zeroth moment of the transfer error can have a first-order term, whereas the first moment has none. A two-state Oja trajectory attains both orders. A variant reproduces the unstable pole exactly but leaves it in the error transfer function because the residues differ. A Kuramoto--Sivashinsky example illustrates the diagnostics.
\end{abstract}

\section{Introduction}
\label{sec:introduction}
\subsection{Background}
Model order reduction approximates input--output behavior with fewer states \cite{obinata2000model,schilders2008model,antoulas2005approximation,Astolff2024forty}. Depending on the application, methods target time-limited or $H^2$ accuracy \cite{goyal2019time,hokanson2020h_2,ackermann2025time}, preserve structure or passivity \cite{sato2018structure,breiten2022passivity,nicodemus2026klap}, compress diagonal state-space models \cite{sakamoto2025compression}, or apply to model reduction of quantum systems \cite{grigoletto2025computing}.

Model reduction for linear time-invariant systems is often evaluated using norms of the transfer error on the imaginary axis. For unstable plants, a small error there does not ensure cancellation of unstable poles in the error transfer function. One approach is to retain the unstable dynamics exactly and reduce only the stable part \cite{Salomon1999new,ahuja2010feedback}.

An iterative projection method may use approximate invariant subspaces before they have converged. Oja flow provides one way to compute such subspaces \cite{oja1982simplified,yan1994global}: with a real-part gap and suitable initial bases, the flows for $A$ and $A^\top$ converge to the dominant right and left invariant subspaces \cite{TsuzukiOhki2025global,kuo2025asymptotic}. Subspace tracking is also used in low-rank filtering \cite{bonnabel2012geometry,TsuzukiOhki2024} and in detectability analysis for time-varying systems \cite{tranninger2022detectability}. Related developments include discrete-time natural power iteration \cite{tsuzuki2025convergence} and Oja-flow reduction of quantum systems \cite{casanova2026quantum}.

\subsection{Scope and contributions}
For exact invariant subspaces, Tsuzuki and Ohki showed that the two-sided Petrov--Galerkin realizations built from the right and left dominant subspaces have the same transfer function, and that both remain minimal if the full realization is minimal \cite[Props.~22 and~23]{TsuzukiOhki2025global}. The two-sided Oja limit gives a modal truncation keeping the $r$ eigenvalues with largest real parts (Proposition~\ref{prop:modeling_error}; cf.\ \cite{varga1995enhanced}). At finite times, however, the computed subspaces need not be invariant. We ask how using finite-time subspaces affects transfer error and whether accurate pole locations suffice for cancellation.

Feng et al.\ bound the full-to-reduced error using projection residuals \cite{feng2017posteriori}; Beattie et al.\ use subspace angles to compare reduced transfers from exact and inexact interpolatory solves \cite[Thm.~3.3]{beattie2012inexact}. We instead analyze additional error relative to exact modal truncation and examine retained unstable poles.
\begin{enumerate}
\item \emph{Pole and residue sensitivity.} The state perturbation is bilinear in the two subspace deviations, but input and output errors can change residues at first order. A fixed contour centered at an isolated semisimple retained eigenvalue separates these orders.
\item \emph{Consequences along Oja flow.} An explicit trajectory attains the distinct orders, and a variant with an invariant trial space shows why an exact unstable pole and a zero right residual do not suffice. The Kuramoto--Sivashinsky example illustrates the distinction for a repeated eigenvalue.
\item \emph{Finite-iterate error.} Relative to modal truncation, Theorem~\ref{thm:finite} separates projector mismatch and the right invariance defect; its bound is reference-dependent.
\end{enumerate}

\subsubsection*{Notation}
Write $\iota=\sqrt{-1}$, $\top$ and $\dagger$ for transpose and conjugate transpose, and $\|\cdot\|_2$ for the induced Euclidean matrix norm. Order eigenvalues by decreasing real part with algebraic multiplicity; a strict gap cannot split a complex conjugate pair. Let $\mathrm{St}(r,n)=\{X\in\mathbb R^{n\times r}:X^\top X=I_r\}$, where $I_{r}$ is the $r$-dimensional identity matrix. For a matrix $M$, write $\sigma_{\min}(M)$ for its smallest singular value, $\sigma(M)$ for its spectrum, and $\kappa_2(M)=\|M\|_2\|M^{-1}\|_2$ if $M$ is invertible. For a transfer function analytic on the open right half-plane after removal of removable singularities, define
\begin{align*}
\| P \| _{H^{\infty}} :=& \sup _{s \in \mathbb{C}, \mathrm{Re}(s) > 0} \| P(s) \| _{2},
\\
\| P \| _{H^{2}} ^{2}:=& \frac{1}{2\pi} \sup _{\alpha >0} \int _{ -\infty} ^{ \infty} \mathrm{Tr}( P(\alpha + \iota \omega )^{\dagger} P(\alpha + \iota \omega )) d\omega .
\end{align*}

\section{Oja flow and model order reduction}
\label{sec:preliminaries}

\subsection{Basic properties of Oja flow}

For $A\in\mathbb R^{n\times n}$, the Oja flow is
\begin{align}
\frac{d}{dt}U(t) =& (I_{n} - U(t) U(t) ^{\top}) A U(t),
\label{eq:Oja_flow}
\end{align}
with $U(0)\in\mathrm{St}(r,n)$. Define $V(t)$ analogously for $A^\top$.
Assume $1\le r<n$ and $\operatorname{Re}\lambda_r(A)>\operatorname{Re}\lambda_{r+1}(A)$. Let $\bar U$ and $\bar V$ be, respectively, orthonormal bases for the right and left real spectral subspaces of $A$ associated with $\lambda_1(A),\ldots,\lambda_r(A)$, the $r$ eigenvalues with largest real parts. Let $\bar U_\perp,\bar V_\perp$ be orthonormal bases of their respective orthogonal complements.

The equilibria are orthonormal bases of invariant subspaces: $\dot U=0$ iff $AU=U(U^\top AU)$. Right multiplication by an orthogonal matrix gives another equilibrium of the same subspace \cite{TsuzukiOhki2025global}.

With this spectral gap condition, the column spaces of $U(t)$ and $V(t)$ converge exponentially to $\operatorname{im}\bar U$ and $\operatorname{im}\bar V$ if $\bar V^\top U(0)$ and $\bar U^\top V(0)$ are nonsingular, respectively \cite{TsuzukiOhki2025global,kuo2025asymptotic}.
Both conditions hold almost surely for orthonormalized Gaussian starts. With $P_U(t)=U(t)U(t)^\top$ and $\bar P_U=\bar U\bar U^\top$, invariance gives $\|\dot U(t)\|_2\le2\|A\|_2\|P_U(t)-\bar P_U\|_2$. Exponential projector convergence makes this bound integrable, so $U(t)$ itself converges. Likewise for $V(t)$; the limiting bases may depend on their starts.

\subsection{Model order reduction via Oja flows}\label{sec:algorithm}

Consider an LTI system with state $x\in\mathbb R^n$, input $u\in\mathbb R^m$, and output $y\in\mathbb R^p$:
\begin{align}
	\frac{d}{dt}x(t) = Ax(t) + Bu(t), \quad y(t) = Cx(t) + Du(t),
	\label{eq:system}
\end{align}
Its transfer function is $P(s)=C(sI_n-A)^{-1}B+D$.
For any real matrix $Y$ with $n$ rows, write $A_Y=Y^\top AY$ and $C_Y=CY$.
For $U,V\in\mathrm{St}(r,n)$ with invertible $V^\top U$, Petrov--Galerkin reduction gives $(MAU,MB,CU,D)$ with $M=(V^\top U)^{-1}V^\top$ \cite{beattie2020revisiting}. At the exact pair $(\bar U,\bar V)$, trial invariance gives $AU=UA_U$ and hence $MAU=A_U$ since $MU=I_r$. At finite Oja times this equality can fail even with invertible overlap, because the trial subspace need not be invariant.

Subspace convergence ensures eventual invertibility \cite{TsuzukiOhki2025global}, but the reduction can break down before convergence. 
For $A=\operatorname{diag}(1,-1)$, take $U(0)$ and $V(0)$ along $(1,2)^\top$ and $(1,-2)^\top$, respectively: their directions $(1,\pm2e^{-2t})^\top$ become orthogonal at $t=\tfrac12\log 2$, so $M$ is undefined. 

\subsection{Related work}
\label{sec:comparison}

Standard balanced truncation (BT) \cite{moore1981principal,gugercin2004survey,antoulas2005approximation}, Krylov projection \cite{bai2002krylov}, and $H^2$ approximation by IRKA \cite{gugercin2008h_2,mlinaric2025irka} do not in general preserve prescribed poles. Extensions to unstable plants include coprime factorization \cite{meyer1990fractional,Breiten2022} and exact stable/unstable separation \cite{Salomon1999new,ahuja2010feedback}. Our BT benchmark uses the latter to retain the unstable part exactly.

\section{Main results}
\label{sec:mor}

\subsection{Classical spectral baseline}\label{sec:error_analysis}

At the two-sided Oja limit, the spectral projector splits $P(s)$ into the retained transfer $P_{\rm rd}(s)$ and the discarded transfer $P_{\rm err}(s)$, which is the exact modal-truncation error.

\begin{prop}\label{prop:modeling_error}
Let $\bar U,\bar V$ be the exact bases from Section~\ref{sec:preliminaries}-A. Define $\Pi=\bar U(\bar V^\top\bar U)^{-1}\bar V^\top$. Then $\Pi$ is the spectral projector and, with $R(s)=(sI_n-A)^{-1}$,
\begin{align}
 P_{\rm rd}(s)&=CR(s)\Pi B+D,\nonumber\\
 &=C_{\bar U}(sI_r-A_{\bar U})^{-1}\bar M B+D,\\
 P_{\rm err}(s)&:=P(s)-P_{\rm rd}(s)\nonumber\\
 &=CR(s)(I_n-\Pi)B\nonumber\\
 &=C_{\bar V_\perp}(sI_{n-r}-A_{\bar V_\perp})^{-1}\bar B,
 \label{eq:modeling_error}
\end{align}
where $\bar M=(\bar V^\top\bar U)^{-1}\bar V^\top$ and $\bar B=(\bar U_\perp^\top\bar V_\perp)^{-1}\bar U_\perp^\top B$. The reduced realization has the retained spectrum; the error realization has the discarded spectrum, counting algebraic multiplicity.
\end{prop}
\begin{proof}
From \cite[Lemma 19]{TsuzukiOhki2025global}, $\bar V^\top\bar U$ is invertible, and $\Pi$ projects onto the first subspace along the second. 
Hence $\Pi=\Psi\begin{bmatrix}I_r&0\\0&0\end{bmatrix}\Psi^{-1}$, where the columns of $\Psi$ form a Jordan basis of $A$ ordered with the retained modes first.
Its complement is $\bar V_\perp(\bar U_\perp^\top\bar V_\perp)^{-1}\bar U_\perp^\top = I_{n} - \Pi$. Both summands are invariant, so $R(s)$ restricts to their respective resolvents in the bases $\bar U$ and $\bar V_\perp$. Splitting $B$ using $\Pi$ and $I_n-\Pi$ gives \eqref{eq:modeling_error}. The two state matrices represent the restrictions of $A$ and inherit their spectra, including Jordan blocks.
\end{proof}

\begin{prop}\label{prop:similar_transformation}
The exact reduced transfer function is invariant under a change of state coordinates, and hence is independent of the choice of minimal realization of $P(s)$.
\end{prop}
\begin{proof}
In $CR(s)\Pi B$, the similarity factors cancel since $R(s)$ and $\Pi$ transform by conjugation. Minimal realizations of $P(s)$ are similar \cite{zhou1996rao}.
\end{proof}

The reduced state matrix is Hurwitz if and only if $A$ is; $\operatorname{Re}\lambda_{r+1}(A)<0$ makes the discarded realization Hurwitz, retaining all modes with nonnegative real part. A nonminimal realization can contain internal modes that are not transfer poles.

\begin{cor}
\label{cor:approximation_error}
If $ \mathrm{Re} (\lambda _{r+1}) <0$, then
\begin{align*}
\| P_{\rm err}(s) \| _{H^{\infty}} < \infty  \mbox{ and } \| P_{\rm err}(s) \| _{H^{2}} < \infty .
\end{align*}
More precisely for the $H^{2}$ norm case,
\begin{align*}
 \| P_{\rm err}(s) \| _{H^{2}} ^{2}
 = &
\mathrm{Tr} \left[ C_{\bar{V}_{\perp}} \int _{0}^{\infty} \mathrm{e}^{A_{\bar{V}_{\perp}} t } \bar{B}
\bar{B}^{\top} \mathrm{e}^{A_{\bar{V}_{\perp}}^{\top} t }
dt C_{\bar{V}_{\perp}} ^{\top} \right] ,
\end{align*}
where $\bar B$ is as in Proposition~\ref{prop:modeling_error}.
\end{cor}

Finiteness alone does not imply accuracy: scaling the discarded input or output can enlarge the error without changing the spectral gap. Modal reduction need not satisfy the interpolation conditions for $H^2$ optimality \cite{meier1967approximation,gugercin2008h_2}.

\subsection{Finite-iterate error}\label{sec:finite}

We first compare the finite-iterate error $\widehat E(s)$ with the exact modal-truncation error $P_{\rm err}(s)$. Their difference separates into two contributions: projector mismatch and the right invariance defect. The identity applies to any orthonormal pair with invertible overlap. We then use the spectral splitting to distinguish pole and residue sensitivity near the Oja limit.

\begin{thm}\label{thm:finite}
Let $U_{\rm f},V_{\rm f}\in\mathrm{St}(r,n)$ be finite-iterate bases with invertible overlap $V_{\rm f}^\top U_{\rm f}$. 
Set $M=(V_{\rm f}^\top U_{\rm f})^{-1}V_{\rm f}^\top$, $Q=U_{\rm f}M$, and $A_r=MAU_{\rm f}$. Write $R_r(s)=(sI_r-A_r)^{-1}$ and $F=AU_{\rm f}-U_{\rm f}A_r$.
With $\widehat P_{r}(s) = CU_{\rm f} R_r(s) M B+D$ and $\widehat E (s) = P(s) -\widehat P_{r} (s)$, away from the full and reduced spectra,
\begin{equation}\label{eq:finite_err}
 \widehat E(s) - P_{\rm err}(s) = CR(s)\big[(\Pi - Q)B+F R_r(s)MB\big].
\end{equation}
For $\delta=\sigma_{\min}(V_{\rm f}^\top U_{\rm f})$, $\epsilon=\|(I_n-U_{\rm f}U_{\rm f}^\top)AU_{\rm f}\|_2$, and $K(s)=\|CR(s)\|_2\|B\|_2$,
\begin{align}
 \|\widehat E(s)-P_{\rm err}(s)\|_2
 &\le b_Q(s)+b_F(s),\label{eq:finite_bound}\\
 b_Q(s)&=K(s)\|\Pi-Q\|_2,\nonumber\\
 b_F(s)&=K(s)\epsilon\|R_r(s)\|_2/\delta^2.\nonumber
\end{align}
Let $\theta_U,\theta_V$ be the largest principal angles between the computed and exact right and left subspaces, respectively. For $e_U=\sin\theta_U$, $e_V=\sin\theta_V$, and $\bar\delta=\sigma_{\min}(\bar V^\top\bar U)$,
\begin{equation}\label{eq:projector_diff}
 \|\Pi-Q\|_2\le (e_U+e_V)/(\bar\delta\delta).
\end{equation}
\end{thm}
\begin{proof}
The identity $(sI_n - A)U_{\rm f} = U_{\rm f}(sI_r - A_r) - F$ gives $R(s)U_{\rm f}-U_{\rm f}R_r(s)=R(s)FR_r(s)$. 
Substitution yields \eqref{eq:finite_err}. Since $\|M\|_2=\|Q\|_2=\|I_n-Q\|_2=1/\delta$ and $F=(I-Q)(I-U_{\rm f}U_{\rm f}^\top)AU_{\rm f}$, the bound $\|CR(s)FR_r(s)MB\|_2\leq
\|CR(s)\|_2\|F\|_2\|R_r(s)\|_2\|M\|_2\|B\|_2$ proves \eqref{eq:finite_bound}. Decompose $\Pi-Q=\Pi(I_n-Q)-(I_n-\Pi)Q$. For the first term use $V_{\rm f}^\top(I_n-Q)=0$ and $\|\bar V^\top(I_n-V_{\rm f}V_{\rm f}^\top)\|_2=e_V$. For the second use $(I_n-\Pi)\bar U=0$ and $\|(I_n-\bar U\bar U^\top)U_{\rm f}\|_2=e_U$. Together with $\| I_n -\Pi\|_2=1/\bar\delta$ \cite{stewart1990matrix}, these give \eqref{eq:projector_diff}.
\end{proof}

\begin{figure}[!t]
\centering
\begin{tikzpicture}[>=Stealth,
  blk/.style={draw,inner sep=2.6pt,font=\footnotesize},
  sum/.style={draw,circle,inner sep=1.8pt,font=\scriptsize},
  lab/.style={font=\scriptsize,inner sep=1.5pt}]
  \node[lab] (u) at (-3.0,1.0) {$u$};
  \node[blk] (mb) at (-1.9,1.0) {$MB$};
  \node[blk] (rr) at (-0.5,1.0) {$R_r(s)$};
  \node[blk] (cu) at (2.2,1.0) {$CU_{\rm f}$};
  \node[lab] (phat) at (3.75,1.0) {$\widehat P_r(s)-D$};
  \draw[->] (u) -- (mb);
  \draw[->] (mb) -- (rr);
  \draw[->] (rr.east) -- (cu.west) coordinate[pos=.35] (tap);
  \draw[->] (cu) -- (phat);
  \node[blk] (f) at (-0.5,0.26) {$F$};
  \draw[->] (tap) |- (f.east);
  \fill (tap) circle (0.9pt);
  \node[sum] (sg) at (-0.5,-0.42) {$+$};
  \node[blk] (pq) at (-1.9,-0.42) {$(\Pi-Q)B$};
  \draw[->] (pq) -- (sg);
  \draw[->] (f.south) -- (sg.north);
  \node[blk] (ip) at (-1.9,-1.15) {$(I_{n}-\Pi)B$};
  \draw (u.south) -- (-3.0,-1.15);
  \fill (-3.0,-0.42) circle (0.9pt);
  \draw[->] (-3.0,-0.42) -- (pq.west);
  \draw[->] (-3.0,-1.15) -- (ip.west);
  \draw[->] (ip.east) -| (sg.south);
  \node[blk] (rs) at (1.0,-0.42) {$R(s)$};
  \node[blk] (cc) at (2.4,-0.42) {$C$};
  \node[lab] (ee) at (3.4,-0.42) {$\widehat E(s)$};
  \draw[->] (sg) -- (rs);
  \draw[->] (rs) -- (cc);
  \draw[->] (cc) -- (ee);
\end{tikzpicture}
\caption{Error system of Theorem~\ref{thm:finite}. Top chain: strictly proper part of $\hat P_{\rm r}(s)$ (direct term $D$ omitted). Bottom chain: $\hat E(s)$ as the ideal discarded transfer plus the two finite-iterate terms, sharing the input $u$.}
\label{fig:error_system}
\end{figure}
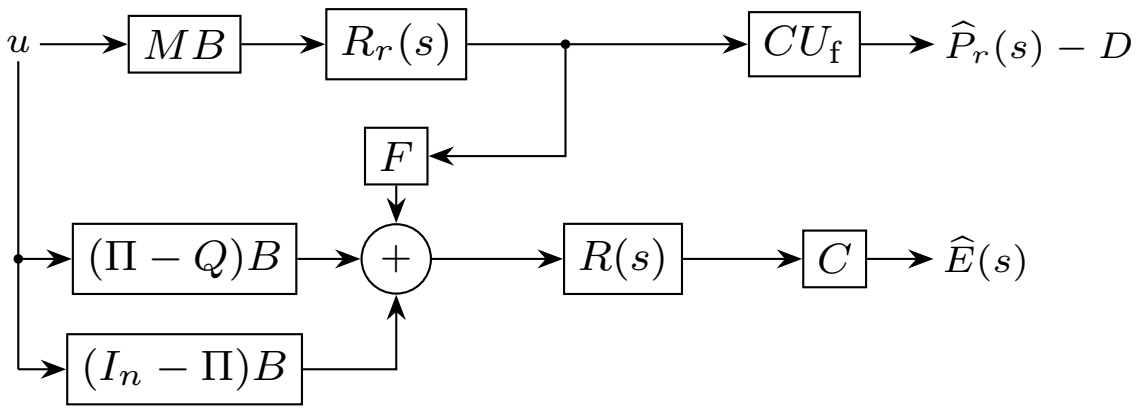

Figure~\ref{fig:error_system} summarizes \eqref{eq:finite_err}.

\begin{prop}[Local state and transfer sensitivity]\label{prop:local}
Suppose $A=\operatorname{diag}(A_1,A_2)$ with $A_1\in\mathbb R^{r\times r}$, $B=(B_1^\top,B_2^\top)^\top$, and $C=[C_1\ C_2]$ in the invariant spectral splitting, and let the finite-iterate bases take graph coordinates $U=(I_r\ X^\top)^\top$ and $V=(I_r\ L^\top)^\top$, where $X,L\in\mathbb R^{(n-r)\times r}$ and $\eta=\max(\|X\|_2,\|L\|_2)<1$. Then:
(i)~the overlap $H=V^\top U=I_r+L^\top X$ is invertible and, with $M_{\rm g}=H^{-1}V^\top$,
\begin{equation}\label{eq:bilinear}
 M_{\rm g}AU-A_1=H^{-1}L^\top(A_2X-XA_1),
\end{equation}
so that $\|M_{\rm g}AU-A_1\|_2=O(\eta^2)$; and
(ii)~the transfer function of $(M_{\rm g}AU,\,M_{\rm g}B,\,CU,\,D)$ satisfies, with $R_1(s)=(sI_r-A_1)^{-1}$ and $P_{\rm rd}(s)=C_1R_1(s)B_1+D$ in these coordinates,
\begin{align}\label{eq:linear_io}
 \widehat P_r(s)-P_{\rm rd}(s)
 &=C_1R_1(s)L^\top B_2+C_2XR_1(s)B_1\nonumber\\
 &\quad+O(\eta^2),
\end{align}
uniformly on each fixed compact set off $\sigma(A_1)$ as $\eta\to0$. The state-matrix error is second order, while the transfer error can be first order.
\end{prop}
\begin{proof}
The graph coordinates lose no generality near the exact subspaces: in spectral coordinates $x=Tz$, partition $T^{-1}U_{\rm f}=[Z_1^\top\ Z_2^\top]^\top$ and $T^\top V_{\rm f}=[Y_1^\top\ Y_2^\top]^\top$; there $Z_1,Y_1$ are invertible, and right multiplication by their inverses gives $X=Z_2Z_1^{-1}$ and $L=Y_2Y_1^{-1}$. The full-state coordinate change leaves the reduced realization unchanged. The basis change $(U,V)\mapsto(US_U,VS_V)$ with invertible factors sends $M_{\rm g}$ to $S_U^{-1}M_{\rm g}$ and induces a similarity of the reduced realization. The graph bases need not be orthonormal: $\sigma_{\min}(H)\ge1-\eta^2$ concerns their overlap, not the Stiefel overlap in Theorem~\ref{thm:finite}.

\emph{(i)} Since $\sigma_{\min}(H)\ge1-\eta^2>0$, $H$ is invertible. Direct multiplication gives $V^\top AU=A_1+L^\top A_2X$, which is \eqref{eq:bilinear}.

\emph{(ii)} In these coordinates $P_{\rm rd}(s)=C_1R_1(s)B_1+D$, and direct multiplication gives $M_{\rm g}B=H^{-1}(B_1+L^\top B_2)=B_1+L^\top B_2+O(\eta^2)$ and $CU=C_1+C_2X$. On a compact set $\mathcal K$ off $\sigma(A_1)$, let $J=\sup_{s\in\mathcal K}\|R_1(s)\|_2$. If $\eta$ is small enough, depending on $\mathcal K$, that $J\|M_{\rm g}AU-A_1\|_2\le 1/2$, the resolvent difference is bounded by $2J^2\|M_{\rm g}AU-A_1\|_2$. Together with $\|H^{-1}\|_2\le (1-\eta^2)^{-1}$, this gives \eqref{eq:linear_io}, with remainder constants depending on $J$ and the state, input, and output blocks.
\end{proof}
Equation~\eqref{eq:bilinear} uses the two-sided Rayleigh quotient and standard graph-coordinate perturbation tools \cite{absil2010twosided,stewart1973bounds,stewart1990matrix}. Otto et al. also vary both projection subspaces, but for a trajectory-fitting objective \cite{otto2022oblique}. Ritz values near simple eigenvalues of $A_1$ move by $O(\eta^2)$, with constants set by eigenvalue conditioning; defective eigenvalues need not obey this rate. Graph deviations depend on the conditioning of the spectral splitting.

\paragraph*{Exact poles need not cancel} Setting $X=0$ in \eqref{eq:bilinear} fixes the reduced state matrix but leaves the first-order input term. For $A=\operatorname{diag}(1,-1)$, $B=C^\top=(1,1)^\top$, $U_{\rm f}=(1,0)^\top$ and $V_{\rm f}=(1,\ell)^\top/\sqrt{1+\ell^2}$ with $0<|\ell|<1$, we have $F=0$ and the unstable pole is exact, but its reduced residue is $1+\ell$ instead of $1$. Thus $\widehat E(s)=1/(s+1)-\ell/(s-1)$ belongs to neither $H^2$ nor $H^\infty$, even though $\widehat E(s)-P_{\rm err}(s)=-\ell/(s-1)$ has imaginary-axis supremum $|\ell|$. Stability requires matching principal parts at every closed-right-half-plane pole of either transfer, taking the part to be zero where a transfer is analytic.

\paragraph*{Contour diagnostics} Brennan et al. relate contour integrals to system realization \cite{brennan2020contour}; here we use them to diagnose transfer error. Fix a positively oriented circle $\Gamma=\{s\in\mathbb{C}:|s-z|=\rho\}$, with $\rho>0$. No full or reduced eigenvalue lies on $\Gamma$. For integers $k\geq0$, define $m_k=(2\pi\iota)^{-1}\int_\Gamma(s-z)^k\widehat E(s)\,ds$. Assume $P_{\rm err}(s)$ is analytic on and inside $\Gamma$. Then replacing $\widehat E(s)$ by $\widehat E(s)-P_{\rm err}(s)$ leaves the integral unchanged. Estimating the integral gives $\|m_k\|_2\leq\rho^{k+1}\sup_{s\in \Gamma} \|\widehat E(s)-P_{\rm err}(s)\|_2$, and \eqref{eq:finite_bound} bounds this supremum. If $z=\lambda$ and the only transfer poles inside are a simple full pole $\lambda$ and a distinct simple reduced pole $\widehat\lambda$, with residues $W,\widehat W$, then $m_0=W-\widehat W$ and $m_1=-(\widehat\lambda-\lambda)\widehat W$.

Now fix such a circle centered at a semisimple eigenvalue $\lambda$ of $A_1$ and enclosing no other eigenvalue of $A_1$. The resolvent $R_1$ has principal part $S_\lambda/(s-\lambda)$ there, where $S_\lambda$ is the spectral projector. Integrating the negative of \eqref{eq:linear_io} on this fixed circle gives, for sufficiently small $\eta$,
\begin{align}
 m_0 &= -C_1 S_\lambda L^\top B_2-C_2 X S_\lambda B_1
         +O(\eta^2),\notag\\
 m_1 &= O(\eta^2).\label{eq:moment_orders}
\end{align}
The factor $s-\lambda$ removes the first-order simple-pole term even for repeated $\lambda$. Keeping the contour fixed and changing the weight from $s-\lambda$ to $s-z$ adds $(\lambda-z)m_0$ to $m_1$, so a fixed offset can restore a linear term. If the cluster splits into simple poles, their negative residue-weighted shifts can cancel; $m_1$ neither measures the largest shift nor certifies pole cancellation in $\widehat E(s)$.

\begin{rem}[Convergence of the iterates]\label{rem:rate}
By \eqref{eq:Oja_flow}, $Z=e^{-At}U(t)$ satisfies $\dot Z=-Z(U^\top AU)$, so $U(t)$ and $e^{At}U(0)$ span the same subspace; cf.\ the proof of \cite[Thm.~12]{TsuzukiOhki2025global}. Likewise for $V(t)$ with $A^\top$. In the respective spectral coordinates, multiply the lower block by the inverse of the upper block (invertible by initial overlap):
\begin{align*}
 X(t)&=e^{A_2t}X(0)e^{-A_1t},\qquad
 L(t)=e^{A_2^\top t}L(0)e^{-A_1^\top t}.
\end{align*}
Let $\Delta=\operatorname{Re}\lambda_r(A)-\operatorname{Re}\lambda_{r+1}(A)>0$. Since Jordan blocks can contribute polynomial factors, $\eta(t)=O(e^{-\gamma t})$ for every $0<\gamma<\Delta$; $\gamma=\Delta$ is allowed if all eigenvalues at the two spectral edges are semisimple. By \eqref{eq:linear_io}, the added transfer error is $O(e^{-\gamma t})$ on compact sets off $\sigma(A_1)$. On the fixed contour, \eqref{eq:moment_orders} gives $m_0=O(e^{-\gamma t})$ and $m_1=O(e^{-2\gamma t})$.
\end{rem}

\paragraph*{A trajectory attaining both orders}
We return to the same two-state system, now following an Oja trajectory to show that both moment orders can be attained. Take initial graph coordinates $X(0)=1$ and $L(0)=2$. With $q=e^{-2t}$, the right and left Oja graph coordinates are $q$ and $2q$. The reduced pole and residue are
\begin{equation*}
 \widehat\lambda=1-\frac{4q^2}{1+2q^2},\qquad
 \widehat W=1+\frac{3q}{1+2q^2}.
\end{equation*}
On a fixed circle centered at $1$ with radius less than $1$, both poles lie inside for large $t$. The moment identities give $m_0=-3q+O(q^3)$ and $m_1=4q^2+O(q^3)$, so both decay orders are attained with $\gamma=\Delta=2$. Yet for every finite $t$ the full pole at $1$ is distinct from $\widehat\lambda$ and remains in the transfer error. In the invariant-trial variant above, the pole locations coincide but the residues do not.

\begin{rem}[Modeling error and conservatism]\label{rem:stopping}
A wrong invariant subspace can have zero residual but a large projector mismatch. The defect bound is linear in $\epsilon$ for fixed $\delta$ and resolvent factors, but small $\delta$ can amplify it. With the reference, \eqref{eq:finite_bound} bounds the additional error at sampled frequencies; a total error bound also includes $\|P_{\rm err}(s)\|_2$. A grid test does not prove accuracy on any frequency band, and it does not prove unstable-pole cancellation. Without the reference, one can still monitor overlap, residuals, transfer samples, and moments about estimated poles, but the projector-mismatch term in \eqref{eq:finite_bound} is not directly available.

The bound uses worst-case norms: $1/\delta^2$ comes from $\|I_n-Q\|_2\|M\|_2$. It separates error sources rather than predicting their magnitude; Section~\ref{sec:numerical_examples} uses residual thresholds and step caps and assesses accuracy separately.
\end{rem}

\section{Numerical Examples}
\label{sec:numerical_examples}

The tests use $n=64$ and $r=9$. The modal references use a symmetric eigendecomposition for Kuramoto--Sivashinsky (KS) and the constructed eigenbasis for the nonnormal tests. The initial bases are thin QR factors of standard Gaussian matrices (NumPy seeds 0/1 for KS right/left, 0/0 for the nonnormal pairs). RK4 uses step $2.5/\|A\|_2$ with thin QR after each full step. For each flow, the stopping test checks $\|(I_n-YY^\top)JY\|_{\rm F}\le10^{-8}$ ($J\in\{A,A^\top\}$) every 50 steps and at the 12,000-step cap. On the right, this Frobenius residual bounds the spectral-norm residual $\epsilon$. The subspace-angle test $\sin\theta_{\max}\le10^{-5}$ uses the reference bases and is applied only after integration. Overlap invertibility is checked separately.

For each plant, $g$ is the maximum absolute total transfer error on the common imaginary-axis grid: DC and 2,000 logarithmically spaced angular frequencies from $10^{-3}$ to $20\max(1,\rho(A))$, where $\rho(A)$ is the spectral radius. The additional error (Add.\ err.) is the maximum of $|\widehat E(s)-P_{\rm err}(s)|$ on the same grid.

SLICOT's \texttt{AB13DD} \cite{bruinsma1990fast} gives all-frequency imaginary-axis peaks that agree with $g$ to the displayed precision in all 22 comparisons (maximum relative difference $0.064\%$, for finite Oja at $\kappa_S=10^3$). For finite Oja at $\kappa_S=10^5$, high-precision evaluation at the returned frequency agrees with the tabulated $g$ to the displayed precision. The peak equals the $H^\infty$ norm for stable errors but does not certify stability.

\subsection{Unstable Kuramoto--Sivashinsky example}\label{sec:ks_example}
\begin{figure}[!tb]
\centerline{\includegraphics[width=\columnwidth]{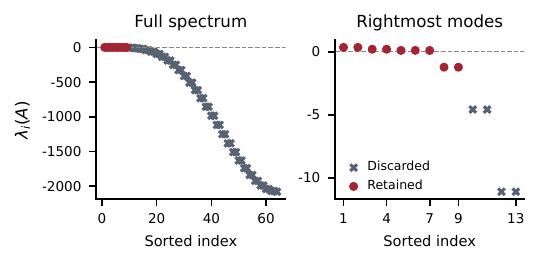}}
\caption{Full KS spectrum and a close-up showing the nine retained internal eigenvalues, not necessarily transfer poles.}
\label{fig:ks_spectrum}
\end{figure}

Consider the linearized periodic Kuramoto--Sivashinsky (KS) equation $w_t=-w_{xx}-w_{xxxx}+\sigma w$ on $(0,6\pi)$ with $\sigma=0.1$. A centered second difference $D_2$ gives $A=-(D_2+D_2^2)+\sigma I_n$. Its real Fourier spectrum is $q_k^2-q_k^4+\sigma$, where $q_k=2\sin(\pi k/n)/h$ and $h=6\pi/n$. At $n=64$, the seven unstable internal modes comprise the constant mode at $0.1$ and three Fourier pairs. The SISO input and output are mean-subtracted, unit-normalized Gaussian profiles of unit width centered at one-quarter and three-quarters of the domain, respectively; $D=0$. Mean subtraction removes the constant mode from the full and exact modal transfers, but not necessarily from the finite-iterate transfer. The full realization is thus nonminimal. With $r=9$, $\lambda_9\simeq-1.225 >-4.589\simeq\lambda_{10}$. The ideal reduced realization is internally unstable, but its transfer error is stable. Figure~\ref{fig:ks_spectrum} shows the retained internal eigenvalues.

Each unstable Fourier pair contributes one pole to the KS transfer, with its two residues summed. We use two BT benchmarks: one with two stable states to match the nine-state modal realization, and one with one stable state to match its minimal transfer degree of four. In the first benchmark, a reordered real Schur form and a Sylvester solve separate the non-Hurwitz block, which is retained unchanged. The second benchmark uses grouped Fourier coordinates. Square-root BT uses the stable Lyapunov Gramians and the singular value decomposition of their factor product. Infinite-band $H^2$ errors are computed by Lyapunov solves or the equivalent pole--residue sum for diagonal stable errors. BT is included as a benchmark for transfer-error magnitude, not for stability under early stopping or roundoff.

\begin{table}[!tb]
\caption{KS errors: $g$ is the common-grid maximum; $H^2$ errors are evaluated over the full frequency range.}
\label{table:ks_comparison}
\centering\setlength{\tabcolsep}{3pt}
\begin{tabular}{@{}lcccc@{}}
\hline
Method & States & Min. deg. & $g$ & $H^2$ error \\ \hline
Exact modal & 9 & 4 & $5.6\times10^{-3}$ & $8.1\times10^{-3}$ \\
Finite Oja & 9 & -- & $5.6\times10^{-3}$ & not certified \\
BT, one stable state & 4 & 4 & $1.8\times10^{-3}$ & $2.6\times10^{-3}$ \\
BT, two stable states & 9 & 5 & $7.1\times10^{-5}$ & $1.6\times10^{-4}$ \\ \hline
\end{tabular}
\end{table}

Table~\ref{table:ks_comparison} shows a larger BT improvement at equal state count than at equal transfer degree. Finite Oja matches modal $g$ to the displayed precision, which does not establish unstable-pole cancellation; its minimal degree was not determined. For BT with two stable states, the common unstable part cancels, so the stable-block Hankel singular value bound $7.74\times10^{-5}$ applies to the total $H^\infty$ error \cite{moore1981principal,antoulas2005approximation}.

\subsection{Finite-iterate diagnostics on KS}
Table~\ref{table:ks_diagnostics} reports the largest Ritz shift after matching the six nonconstant unstable modes to dense eigensolver targets by minimum total distance, counting multiplicities. The maxima of $|m_k|$ use three circles of radius $0.0025$ centered at the analytic Fourier pole locations. A 128-node trapezoidal rule measures each cluster without fitting individual residues. The Step column gives the cap; in the last row the right and left flows used 5,150 and 5,000 steps, respectively.

\begin{table}[!tb]
\setlength{\tabcolsep}{3.2pt}
\caption{Finite-iterate KS diagnostics. Moments cover three selected clusters; Shift covers six nonconstant unstable modes.}
\label{table:ks_diagnostics}
\centering
\begin{tabular}{@{}rccccc@{}}
\hline
Step & $\delta$ & Add.\ err. & $\max |m_0|$ & $\max |m_1|$ & Shift \\ \hline
1000 & 0.9979 & $1.5\times10^{-2}$ & $1.0\times10^{-3}$ & $3.4\times10^{-5}$ & $1.2\times10^{-4}$ \\
2500 & 1.0000 & $3.9\times10^{-6}$ & $2.6\times10^{-7}$ & $1.5\times10^{-12}$ & $5.2\times10^{-12}$ \\
4000 & 1.0000 & $3.8\times10^{-9}$ & $5.5\times10^{-11}$ & $3.2\times10^{-14}$ & $4.8\times10^{-13}$ \\
5150 & 1.0000 & $2.1\times10^{-11}$ & $1.1\times10^{-13}$ & $3.3\times10^{-14}$ & $4.9\times10^{-13}$ \\ \hline
\end{tabular}
\end{table}

At step 2,500, the maximum shift of the six matched Ritz values is $5.2\times10^{-12}$, versus a maximum residue-sum mismatch of $2.6\times10^{-7}$ over the three contours. From steps 1,000 to 2,500, $\max|m_0|$ and $\max|m_1|$ drop by 3.6 and 7.4 decades, consistent with \eqref{eq:moment_orders} but not evidence of asymptotic rates. The last two shifts fall below $9\times10^{-14}$ with analytic Fourier targets. At step 4,000, $\max|m_1|$ reaches its empirical floor but $\max|m_0|$ does not; these floors reflect quadrature and reference sensitivity. The grid maximum of \eqref{eq:finite_bound} is $8.2\times10^2$ to $2.3\times10^4$ times the sampled additional error.

\subsection{Non-normal stress test}\label{sec:nonnormal}
Tables~\ref{table:nonnormal_diagnostics} and \ref{table:nonnormal} use six systems $A=S\Lambda S^{-1}$ with fixed SISO profiles and spectrum (seven unstable modes, a gap at $r=9$). Redrawing the orthogonal factors of $S$ at each $\kappa_S=\kappa_2(S)$ prevents isolating projection conditioning. Across three grids, the peak direct/Schur-split discrepancy divided by the larger of one and the direct response peak reaches $3.3\times10^{-4}$; this is not an error bound.

Both flows met the residual and post hoc angle criteria for KS and the first two stress cases. For $\kappa_S\geq10^2$, time at the cap drops from $2.27$ to $0.00418$. Continuous-flow and RK4 angle sines agree within $5\times10^{-8}$ at the cap, a check on angles only. The capped runs in Table~\ref{table:nonnormal} stop at unequal integration times. They do not establish converged accuracy or a diagnostic advantage over BT.

\begin{table}[!tb]
\caption{Non-normal diagnostics on the common frequency grid.}
\label{table:nonnormal_diagnostics}
\centering
\begin{tabular}{rcccc}
\hline
$\kappa_S$ & $\delta$ & Add.\ err. & $\max b_Q$ & $\max b_F$ \\ \hline
$1$ & $1.00$ & $7.1\times10^{-11}$ & $5.5\times10^{-9}$ & $1.9\times10^{-7}$ \\
$10$ & $0.356$ & $3.1\times10^{-11}$ & $2.3\times10^{-8}$ & $2.7\times10^{-6}$ \\
$10^2$ & $0.0619$ & $2.1\times10^{-4}$ & $3.3\times10^{-1}$ & $3.0\times10^{2}$ \\
$10^3$ & $0.00556$ & $6.7\times10^{2}$ & $2.1\times10^{4}$ & $4.7\times10^{9}$ \\
$10^4$ & $4.3\times10^{-4}$ & $6.9\times10^{1}$ & $3.6\times10^{6}$ & $2.0\times10^{12}$ \\
$10^5$ & $7.8\times10^{-5}$ & $9.0\times10^{1}$ & $1.4\times10^{8}$ & $6.1\times10^{13}$ \\ \hline
\end{tabular}
\end{table}

For $\kappa_S\le10$, the sampled additional error is below $10^{-10}$. In capped runs, small $\delta$ and large reduced resolvent norms amplify $b_F(s)$, a bound rather than a measured contribution. The Oja total error uses the dense full response; the additional error and modal total error use the constructed retained and discarded transfers, respectively. BT uses its Schur-split stable error.

Unlike the capped-flow comparison, the test of Proposition~\ref{prop:local} fixes one plant ($\kappa_S=10^2$) and varies only the graph perturbations, independently of convergence or stopping time. We set $X=hX_0$ and $L=hL_0$ with fixed unit-norm directions $(X_0,L_0)$ for $|h|$ from $3\times10^{-3}$ to $3\times10^{-6}$. Denote the transfer perturbations at $\pm h$ by $\Delta_\pm(s)$. On the common grid, the maximum magnitude of $(\Delta_+(s)-\Delta_-(s))/2$ scales linearly in $|h|$, while that of $(\Delta_+(s)+\Delta_-(s))/2$ and the state-matrix shift scale quadratically (observed slopes within $0.01$ of one and two, respectively).

\begin{table}[!tb]
\caption{Non-normal test: sampled total errors at equal realization size ($r=9$). Capped RK4 runs have unequal integration times.}
\label{table:nonnormal}
\centering
\begin{tabular}{cccc}
\hline
$\kappa_S$ & $g$ (modal) & $g$ (Oja) & $g$ (BT) \\ \hline
$1$ & $3.1\times10^{-3}$ & $3.1\times10^{-3}$ & $1.4\times10^{-3}$ \\
$10$ & $3.5\times10^{-3}$ & $3.5\times10^{-3}$ & $4.2\times10^{-4}$ \\
$10^2$ & $8.7\times10^{-2}$ & $8.7\times10^{-2}$\textsuperscript{*} & $9.5\times10^{-3}$ \\
$10^3$ & $7.3\times10^{-1}$ & $6.7\times10^{2}$\textsuperscript{*} & $1.1\times10^{-2}$ \\
$10^4$ & $2.0$ & $6.7\times10^{1}$\textsuperscript{*} & $4.3\times10^{-1}$ \\
$10^5$ & $2.4\times10^{1}$ & $6.6\times10^{1}$\textsuperscript{*} & $7.5$ \\ \hline
\multicolumn{4}{l}{$^*$Both Oja flows reached the step cap.}
\end{tabular}
\end{table}

\section{Conclusion}
\label{sec:conclusion}
Even an exactly reproduced unstable pole can remain in $\widehat E(s)$ if its residue differs between the full and reduced models. Near the Oja limit, the state perturbation is second order but residues can change at first order. On a fixed contour centered at a semisimple retained eigenvalue and enclosing no other full-order eigenvalue, $m_0$ can have a first-order term, whereas $m_1$ has none. The moments neither detect poles outside the contour nor certify cancellation inside it. Even a small all-frequency imaginary-axis error does not certify stability. Exact preservation of the non-Hurwitz transfer contribution and a Hurwitz approximation of the stable part suffice for a stable error.

\section*{Acknowledgment}
Generative AI (Genspark Super Agent \cite{gensparkAI}) assisted in finding literature discussed in Section \ref{sec:introduction}, supporting numerical simulations in Section \ref{sec:numerical_examples}, and editing and revising the whole text. The author verified all proofs and takes full responsibility for the content of the paper.

\end{document}